\documentclass[11pt, twoside]{article}
\usepackage{amssymb, amsmath, amsthm}
\usepackage[left=20mm, right=20mm, bottom=25mm, top=25mm]{geometry}
\usepackage{inputenc}
\usepackage{fancyhdr}
\usepackage{tikz}
\usetikzlibrary{positioning}
\usepackage{titling}
\usepackage{hyperref}
\predate{}
\postdate{}
\usepackage{lipsum}
\usepackage{titling}
\usepackage{xcolor}
\usepackage{placeins}
\usepackage{tikz}
\usepackage{verbatim}
\usepackage{titling}
\usepackage[T1]{fontenc}
\usepackage{currvita}
\usepackage{bbm}
\usepackage{enumitem}
\usepackage{cleveref}
\usepackage{caption}
\newtheorem{theorem}{Theorem}

\newtheorem{claim}{Claim}

\newtheorem{conjecture}[theorem]{Conjecture}

\theoremstyle{definition}

\theoremstyle{remark}

\newcommand\sat{\textnormal{sat}}

\allowdisplaybreaks

\begin{document}
\newcommand{\Addresses}{
\bigskip
\footnotesize

\medskip

\noindent Maria-Romina~Ivan, \textsc{Department of Pure Mathematics and Mathematical Statistics, Centre for Mathematical Sciences, Wilberforce Road, Cambridge, CB3 0WB, UK.}\par\noindent\nopagebreak\textit{Email address: }\texttt{mri25@dpmms.cam.ac.uk}

\medskip

\noindent Sean~Jaffe, \textsc{Department of Pure Mathematics and Mathematical Statistics, Centre for Mathematical Sciences, Wilberforce Road, Cambridge, CB3 0WB, UK.}\par\noindent\nopagebreak\textit{Email address: }\texttt{scj47@cam.ac.uk}}

\pagestyle{fancy}
\fancyhf{}
\fancyhead [LE, RO] {\thepage}
\fancyhead [CE] {MARIA-ROMINA IVAN AND SEAN JAFFE}
\fancyhead [CO] {THE BOUNDED-LINEAR DICHOTOMY IN POSET SATURATION IS FALSE}
\renewcommand{\headrulewidth}{0pt}
\renewcommand{\l}{\rule{6em}{1pt}\ }
\title{\Large{\textbf{THE BOUNDED-LINEAR DICHOTOMY IN POSET SATURATION IS FALSE}}}
\author{MARIA-ROMINA IVAN AND SEAN JAFFE}
\date{ }
\maketitle
\begin{abstract}
Given a finite poset $\mathcal P$, the size of the smallest $\mathcal F\subseteq\mathcal P([n])$ such that it does not contain an induced copy of $\mathcal P$, but $\mathcal F\cup\{X\}$ contains such a copy whenever $X\in\mathcal P([n])\setminus\mathcal F$, is called the saturation number of $\mathcal P$, denoted by $\sat^*(n,\mathcal P)$.

One of the main conjectures in poset saturation is that $\sat^*(n,\mathcal P)$ exhibits a sharp dichotomy, namely that for a given $\mathcal P$ the saturation number is either bounded or at least linear in $n$. This has been proven for a wide range of posets such as the antichain, the linear sum of any two posets with an antichain in the middle, and most recently for all posets on at most 4 points. Furthermore, a weaker dichotomy has been established, namely that the saturation number is either bounded or at least $2\sqrt n$.

In this paper we show that the original bounded versus linear conjecture is false, that 4 points is the exact threshold, and that the bounded or at least $\sqrt n$ dichotomy is not just a theoretical possibility. More precisely, we exhibit a 5-point poset whose saturation number is $\Theta(\sqrt n)$.
\end{abstract}

\textbf{AI Statement.} The example in this paper, as well as the construction, was found with the help of AI tools. Multiple prompts were needed to find the simplest example, which is the one presented here.

The presentation, the organisation of the paper and the write-up have been done from scratch by the authors. As such, the paper bears little resemblance to the generated AI output. The goal has been to produce a clean and intuitive argument and remove unnecessary effort for the readers.
\section{Introduction}
Given two posets $\mathcal P$ and $\mathcal Q$, we say that $(\mathcal Q, \leq')$ contains an \textit{induced copy} of a poset $(\mathcal P, \leq)$ if there exists an injective function $f:\mathcal P\rightarrow\mathcal Q$ such that $f(x)\leq' f(y)$ if and only if $x\leq y$. The poset $(\mathcal Q, \leq')$ is thought of as the host environment. In what follows, all posets are finite. The canonical environment for finite posets is the power set of $[n]=\{1,2,\dots,n\}$ equipped with the partial order given by set inclusion.

Let $\mathcal P$ be a fixed poset. We say that a family $\mathcal F$ of subsets of $[n]=\{1,2,\dots,n\}$ is $\mathcal P$-\textit{saturated} if $\mathcal F$ does not contain an induced copy of $\mathcal P$, but for every subset $S$ of $[n]$ such that $S\notin\mathcal F$, the family $\mathcal F\cup \{S\}$ contains such a copy. We denote by $\text{sat}^*(n, \mathcal P)$ the size of the smallest $\mathcal P$-saturated family of subsets of $[n]$. In general, we refer to $\text{sat}^*(n, \mathcal P)$ as the \textit{induced saturation number} of $\mathcal P$.

This notion, inspired by saturation for graphs, was introduced by Ferrara, Kay, Kramer, Martin, Reiniger, Smith and Sullivan \cite{ferrara2017saturation}. Despite their similarity, graph saturation and poset saturation are vastly different, partially due to the rigidity of \textit{induced} copies of posets.

One of the main open problems in poset saturation, as highlighted by Freschi, Piga, Sharifzadeh and Treglown \cite{freschi2023induced}, is to determine the best possible general lower bound for unbounded saturation numbers. In this direction, Keszegh, Lemons, Martin, Pálvölgyi and Patkós made the following conjecture.

\vspace{2em}
\begin{conjecture}[\cite{keszegh2021induced}] Let $\mathcal P$ be a finite poset. Then, either $\text{sat}^*(n,\mathcal P)=O(1)$, or $\text{sat}^*(n,\mathcal P)\geq n+1$.    
\end{conjecture}

A natural weakening of Conjecture 1 is that for any poset $\mathcal P$, the saturation number $\sat^*(n,\mathcal P)$ is either bounded or at least linear in $n$. Moreover, a stronger variant of this, known as the bounded versus linear dichotomy, is that for any poset $\mathcal P$, the saturation number $\sat^*(n,\mathcal P)$ is either bounded or linear. This has been shown for quite a few posets such as the butterfly \cite{ivan2020saturationbutterflyposet, keszegh2021induced}, the diamond for which the exact saturation number was found to be $n+1$ \cite{diamond-exact}, the antichain \cite{bastide2024exact} and the poset $\mathcal N$ \cite{N}. 

More generally, the bounded versus linear dichotomy was established by Ivan and Jaffe for all posets on at most 4 points \cite{4-points}. Furthermore, Ivan and Jaffe also showed, as a generalisation of their work on the diamond, that the linear sum of a poset, an antichain of size at least 2, and any other poset, is at least linear \cite{sums}.
\\  

In general, it has been shown that the growth of $\text{sat}^*(n,\mathcal P)$ has indeed a dichotomy. Keszegh, Lemons, Martin, P{\'a}lv{\"o}lgyi and Patk{\'o}s \cite{keszegh2021induced} proved that for any poset the induced saturation number is either bounded or at least $\log_2(n)$ for large $n$. Later, Freschi, Piga, Sharifzadeh and Treglown \cite{freschi2023induced} improved this result by replacing $\log_2 (n)$ with $2\sqrt{n}$ for large $n$. Both results rely on certain notions of \textit{separability} for a family of sets, which we explain briefly below.

We say that a family $\mathcal F\subseteq\mathcal P([n])$ \textit{separates the ground set} if, for any two distinct elements $i,j\in[n]$, there exists a set in $\mathcal F$ that contains one but not the other, and we say that it \textit{strongly separates the ground set} if for every $i\in[n]$ there exist $A,B\in\mathcal F$ such that $A\setminus B=\{i\}$. It was shown in \cite{keszegh2021induced,ferrara2017saturation} that the existence of an $n_0$ and a $\mathcal P$-saturated family in $\mathcal P([n_0])$ that does not separate the elements of the ground set implies that $\mathcal P$ has bounded saturation number. Conversely, if a family separates the ground set $[n]$, it has size at least $\log_2(n)$. Therefore, $\mathcal P$ has bounded saturation number if and only if there exists a saturated family that does not separate the ground set. The analogous statement for strong separability was proved in \cite{freschi2023induced} where the lower bound was improved to $2\sqrt n$.
\\

But what \textit{really} determines if a poset does or does not have unbounded saturation number? 

The separability condition tells us nothing about the intrinsic properties a poset must have in order for such a family to exist. In fact, we are still far from having even a conjectural characterisation of the posets with bounded saturation number.

Partial progress towards answering this question was made in \cite{ferrara2017saturation} where it was shown that if a poset has at least two elements and the \textit{unique cover twin property (UCTP)}, then it has unbounded saturation number. In a poset, $y$ covers $x$ if $x<y$ and there is no $z$ with $x<z<y$. We say that a poset has the UCTP if, for any two elements $p_1$ and $p_2$ of the poset, if $p_2$ covers $p_1$, then there exists $p_3$, called their \textit{twin}, that is comparable with exactly one of $p_1$ and $p_2$. We mention that in the literature there is some variation when it comes to the definitions of the UCTP and that of the twin. They are equivalent as far as the results are concerned.

Therefore, if a poset has the UCTP, then its saturation number is at least $2\sqrt n$ for large $n$ -- more precisely, for $n\geq12$. Unfortunately this is not a characterisation as there exist posets with unbounded saturation number that do not have the UCTP, for example two distinct copies (parallel sum) of $C_2$ (chain of length 2) \cite{keszegh2021induced}.
\\

In this paper we refute all three of the above conjectures by exhibiting a poset with saturation number of order $\sqrt n$. Moreover, this poset has 5 points, showing that 4 points is the exact threshold where the bounded versus linear dichotomy breaks. One could also ask at this point if the UCTP, which is strong enough to force a poset to have unbounded saturation number, is strong enough to in fact force at least linear saturation number? The answer is no as our example has the UCTP.\\

Let $\mathcal{N}^+$ be the poset whose Hasse diagram is depicted below.
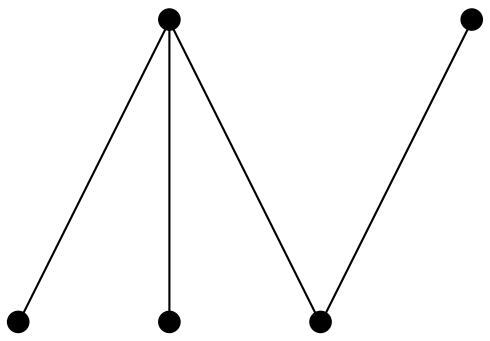
\begin{figure}[h]
    \centering
    \begin{tikzpicture}
        \draw (0,0) -- (0,2) -- (1,0) -- (2,2);
        \draw (-1,0) -- (0,2);
        \node at (0,0) {$\bullet$};
        \node at (-1,0) {$\bullet$};
        \node at (1,0) {$\bullet$};
        \node at (0,2) {$\bullet$};
        \node at (2,2) {$\bullet$};
    \end{tikzpicture}
    \caption*{The poset $\mathcal{N}^+$}
\end{figure}
\FloatBarrier
It is an easy check to see that $\mathcal N^+$ has the UCTP, hence its saturation number is at least $2\sqrt n$ for $n\geq12$. In this paper we prove that this is indeed the right order of growth.
\begin{theorem}
\label{main2}
    We have that $$\sat^*(n,\mathcal N^+)=\Theta(\sqrt n).$$
\end{theorem}
It is perhaps surprising that $\mathcal N^+$ can be obtained from $\mathcal N$, whose saturation number is linear \cite{N}, simply by duplicating one of its minimal elements. Thus, adding a single point can reduce the order of growth of the saturation number from $n$ to $\sqrt n$.

In order to prove the theorem we must exhibit $\mathcal N^+$-saturated families of size about $\sqrt n$. The proof idea is to put most of the elements of the ground set in a grid and look at the sets given by the partitions of the grid into columns, rows and cyclic diagonals, as well as at their complements. We then use 3 special elements of the ground set to make the sets originating from different partitions pairwise incomparable.

This construction is not accidental since, if $n=k^2$ and each cell of the $k\times k$ grid contains exactly one element, the collection of columns and complements of rows is a canonical example of a family of sets of size $2\sqrt n$ that strongly separates the ground set. The idea of using a grid was known in the community, and this example is explicitly mentioned in the work of Freschi, Piga, Sharifzadeh and Treglown \cite[Example 3.1]{freschi2023induced}, who suggested that it might indicate how to construct saturated families of order $\sqrt n$. 

\section{Proof of Theorem~\ref{main2}}
As mentioned above, it is a straightforward visual check to see that $\mathcal{N}^+$ has the UCTP, hence $\text{sat}^*(n,\mathcal{N}^+)\geq 2\sqrt{n}$ for all $n\geq 12$. We will construct, for large enough $n$, an $\mathcal{N}^+$-saturated family with size of order $\sqrt{n}$, hence establishing that
$$\text{sat}^*(n,\mathcal{N}^+) = \Theta(\sqrt{n}).$$

We first consider the case when $n = k^2+3$, for some $k\in \mathbb{N}$ such that $k\geq3$, and construct an $\mathcal{N}^+$-saturated family of size $6k+8 = 6\sqrt{n-3}+8 = 6\sqrt{n}+ O(1)$. We then modify this construction slightly to construct the desired saturated family for a general $n$.

\begin{theorem}
    \label{special k}
Let $n=k^2+3$ where $k\in\mathbb N$, $k\geq3$. We then have $$6\sqrt{n-3}+8=6k+8\geq\sat^*(n,\mathcal N^+)\geq 2\sqrt n.$$
\end{theorem}
\begin{proof}
First, since $k\geq3$, we have that $n\geq 12$, and so $\sat^*(n,\mathcal N^+)\geq2\sqrt n$.

We now construct an $\mathcal N^+$-saturated family of size $6k+8$ as follows.

Let $W= \{n-2,n-1,n\}$. We arrange the elements $[n]\setminus W = [k^2]$ in a $k\times k$ grid, with exactly one element in each cell. We partition the grid via columns, rows, and cyclic diagonals, and for each partition we take certain sets, as well as use one element at a time from $W$ to make sets from different partitions pairwise incomparable.

More precisely, let
$$\mathcal{C} = \{\text{all }k\text{-sets that form a column}\},$$
$$\mathcal{R} = \{\text{all }k\text{-sets that form a row}\},$$
$$\mathcal{D} = \{\text{all }k\text{-sets that form a diagonal, i.e.~cells $(i,j)$ with $i+j$ constant mod $k$}\}.$$
Next, we define the following families of sets:
$$\mathcal{F}_{n-2} = \{A\cup \{n-2\}: A\in\mathcal{C}\}\cup \{A^c\cup \{n-2,n-1\}: A\in\mathcal{C}\}\cup\big\{\{n-2,n-1\},\ [k^2]\cup \{n-2\}\big\},$$
$$\mathcal{F}_{n-1} = \{A\cup \{n-1\}:A\in\mathcal{R}\}\cup \{A^c\cup \{n-1,n\}:A\in\mathcal{R}\}\cup \big\{\{n-1,n\},\ [k^2]\cup\{n-1\}\big\},$$
$$\mathcal{F}_n = \{A\cup \{n\}:A\in\mathcal{D}\}\cup \{A^c\cup \{n,n-2\}:A\in\mathcal{D}\}\cup \big\{\{n-2,n\},\ [k^2]\cup\{n\}\big\}.$$

Here, complements of subsets of $[k^2]$ are taken within $[k^2]$. For a visual guide, we give below a concrete example where $k=4$ and $n=19$.

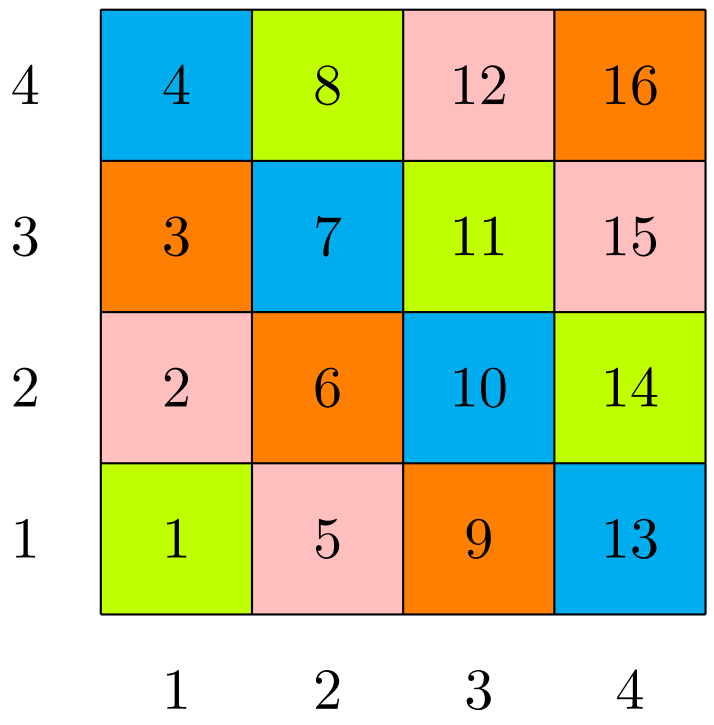
\begin{figure}[h]
    \centering
    \begin{tikzpicture}
        \fill[cyan] (0,0) rectangle ++(1,1);
        \node at (0.5,0.5) {$4$};
        \fill[cyan] (1,-1) rectangle ++(1,1);
        \node at (1.5,-0.5) {$7$};
        \fill[cyan] (2,-2) rectangle ++(1,1);
        \node at (2.5,-1.5) {$10$};
        \fill[cyan] (3,-3) rectangle ++(1,1);
        \node at (3.5,-2.5) {$13$};

        \fill[lime] (1,0) rectangle ++(1,1);
        \node at (1.5,0.5) {$8$};
        \fill[lime] (2,-1) rectangle ++(1,1);
        \node at (2.5,-0.5) {$11$};
        \fill[lime] (3,-2) rectangle ++(1,1);
        \node at (3.5,-1.5) {$14$};
        \fill[lime] (0,-3) rectangle ++(1,1);
        \node at (0.5,-2.5) {$1$};

        \fill[pink] (2,0) rectangle ++(1,1);
        \node at (2.5,0.5) {$12$};
        \fill[pink] (3,-1) rectangle ++(1,1);
        \node at (3.5,-0.5) {$15$};
        \fill[pink] (0,-2) rectangle ++(1,1);
        \node at (0.5,-1.5) {$2$};
        \fill[pink] (1,-3) rectangle ++(1,1);
        \node at (1.5,-2.5) {$5$};

        \fill[orange] (3,0) rectangle ++(1,1);
        \node at (3.5,0.5) {$16$};
        \fill[orange] (0,-1) rectangle ++(1,1);
        \node at (0.5,-0.5) {$3$};
        \fill[orange] (1,-2) rectangle ++(1,1);
        \node at (1.5,-1.5) {$6$};
        \fill[orange] (2,-3) rectangle ++(1,1);
        \node at (2.5,-2.5) {$9$};

        \node at (-0.5,0.5) {$4$};
        \node at (-0.5,-0.5) {$3$};
        \node at (-0.5,-1.5) {$2$};
        \node at (-0.5,-2.5) {$1$};

        \node at (0.5,-3.5) {$1$};
        \node at (1.5,-3.5) {$2$};
        \node at (2.5,-3.5) {$3$};
        \node at (3.5,-3.5) {$4$};

        \draw (0,1) -- (4,1);
        \draw (0,0) -- (4,0);
        \draw (0,-1) -- (4,-1);
        \draw (0,-2) -- (4,-2);
        \draw (0,-3) -- (4,-3);

        \draw (0,1) -- (0,-3);
        \draw (1,1) -- (1,-3);
        \draw (2,1) -- (2,-3);
        \draw (3,1) -- (3,-3);
        \draw (4,1) -- (4,-3);
    \end{tikzpicture}
    \caption*{Grid when $k=4$, $n=19$.}
    \label{fig:placeholder}
\end{figure}
\FloatBarrier

In this setting, one has
$$\mathcal{C} = \big\{\{1,2,3,4\}, \{5,6,7,8\}, \{9,10,11,12\}, \{13,14,15,16\}\big\}$$
$$\mathcal{R} = \big\{\{1,5,9,13\}, \{2,6,10,14\}, \{3,7,11,15\}, \{4,8,12,16\}\big\}$$
$$\mathcal{D} = \big\{\{1,8,11,14\}, \{2,5,12,15\}, \{3,6,9,16\}, \{4,7,10,13\}\big\},$$
and so, for example,
\begin{align*}
    \mathcal{F}_{17} = &\ \big\{\{1,2,3,4,17\}, \{5,6,7,8,17\}, \{9,10,11,12,17\}, \{13,14,15,16,17\}\big\}\\
    & \cup \big\{\{5,6,7,8,9,10,11,12,13,14,15,16,17,18\}, \{1,2,3,4,9,10,11,12,13,14,15,16,17,18\},\\
    &\hspace{1.2em}\{1,2,3,4,5,6,7,8,13,14,15,16,17,18\}, \{1,2,3,4,5,6,7,8,9,10,11,12,17,18\}\big\}\\
    & \cup \big\{\{17,18\}, [16]\cup\{17\}\big\}
\end{align*}

Finally, let $\mathcal{F} = \{\emptyset,[n]\}\cup\mathcal{F}_{n-2}\cup\mathcal{F}_{n-1}\cup \mathcal{F}_n$.

For every $i\in W$, $|\mathcal{F}_i| = 2k+2$, and since the $\mathcal{F}_i$ are pairwise disjoint, we have that $|\mathcal{F}| = 6k+8$, and we shall show that $\mathcal F$ is $\mathcal N^+$-saturated.

\begin{claim}
    $\mathcal{F}$ is $\mathcal{N}^+$-free.
\end{claim}
\begin{proof}
We begin with the following observation. If $A\in\mathcal{F}_i$ and $B\in \mathcal{F}_j$ for $i\neq j$, then $A$ and $B$ are incomparable. Indeed, if $A\subseteq B$, then, since $i\in A$ and $j\in B$, we have that $i,j\in B$. This in turn implies by construction that $B$ is either $\{i,j\}$ or $X^c\cup\{i,j\}$, where $X$ is in $\mathcal{C}\cup\mathcal{R}\cup\mathcal{D}$. The former cannot happen, as then $A$ would need to be a singleton or $\emptyset$, both of which are not in $\mathcal{F}_i$. If instead $B=X^c\cup\{i,j\}$ for some $X$ in $\mathcal C\cup\mathcal R\cup\mathcal D$, $A$ cannot be equal to $Y\cup\{i\}$, for some $Y$ in $\mathcal{C}\cup\mathcal{R}\cup\mathcal{D}$. This is because $i\neq j$, hence $X$ and $Y$ are in different partitions, and any two elements of different partitions contain one element (cell) in common -- thus $Y$ would contain an element of $X$. Therefore $A$ must either contain $l\in W\setminus\{i,j\}$, or $A=[k^2]\cup\{i\}$, both leading to a contradiction. Hence, $A$ and $B$ are incomparable.

We are now ready to prove that $\mathcal{F}$ is $\mathcal{N}^+$-free. Since $\emptyset$ and $[n]$ cannot participate in a copy of $\mathcal{N}^+$, and in light of the above observation, this means that if $\mathcal{F}$ contains an $\mathcal{N}^+$, its elements must lie entirely in some $\mathcal{F}_i$ for some $i\in W$. By relabelling if necessary, we may assume without loss of generality that $i=n-2$. We would therefore have in $\mathcal{F}_{n-2}$ the following diagram, where $X,Y\in\mathcal F_{n-2}$.

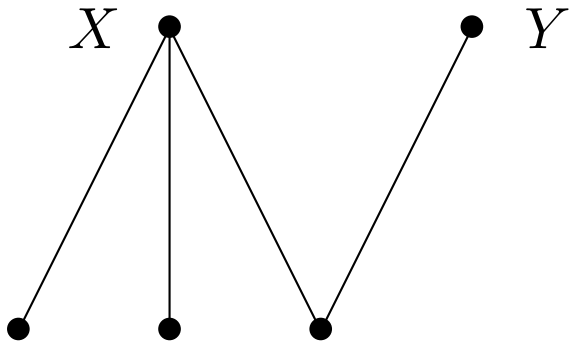
\begin{figure}[h]
    \centering
    \begin{tikzpicture}
        \draw (0,0) -- (0,2) -- (1,0) -- (2,2);
        \draw (-1,0) -- (0,2);
        \node at (0,0) {$\bullet$};
        \node at (-1,0) {$\bullet$};
        \node at (1,0) {$\bullet$};
        \node at (0,2) {$\bullet$};
        \node at (2,2) {$\bullet$};

        \node at (-0.5,2) {$X$};
        \node at (2.5,2) {$Y$};
    \end{tikzpicture}
    \label{fig:placeholder}
\end{figure}
\FloatBarrier

Since both $X$ and $Y$ contain a set of $\mathcal F_{n-2}$ they can only be $[k^2]\cup\{n-2\}$ or $A^c\cup \{n-2,n-1\}$ for some $A\in \mathcal{C}$.

If $X = A^c\cup \{n-2,n-1\}$ and $Y = B^c\cup\{n-2,n-1\}$ for some $A,B\in\mathcal{C}$ such that $A\neq B$, then the only element in $\mathcal{F}_{n-2}$ below $X$ and incomparable to $Y$ is $B\cup \{n-2\}$. However, this is a contradiction as we need two such elements for our copy.

If instead $X = A^c\cup \{n-2,n-1\}$ for some $A\in\mathcal C$ and $Y = [k^2]\cup \{n-2\}$, then the only element below $X$ in $\mathcal F_{n-2}$ that is incomparable to $Y$ is $\{n-2,n-1\}$. This is again a contradiction as we need two such elements for our copy.

Finally, if $X = [k^2]\cup \{n-2\}$ and $Y = A^c\cup \{n-2,n-1\}$ for some $A\in\mathcal C$, the only element below $X$ in $\mathcal F_{n-2}$ that is incomparable to $Y$ is $A\cup \{n-2\}$, again a contradiction as we need two distinct such elements in the $\mathcal{N}^+$.

Therefore, in all cases we get a contradiction, which implies that $\mathcal{F}$ is indeed $\mathcal{N}^+$-free.
\end{proof}
\begin{claim}$\mathcal F$ is $\mathcal N^+$-saturated.\end{claim}
\begin{proof}
Let $X\not\in\mathcal{F}$. We will show that $\mathcal F\cup\{X\}$ contains an induced copy of $\mathcal N^+$. Based on how $X$ intersects $W$, we have the following cases.

\noindent\textbf{Case 1.} $X\subseteq [k^2]$ -- in other words $X\cap W = \emptyset$.

In this case, since $k\geq 3$, there exist at least two distinct columns, $A$ and $B$, that do not contain $X$ -- this is because columns are pairwise disjoint, and so at most one column can contain $X$. 

Therefore, the following sets, $X, A\cup\{n-2\}, B\cup \{n-2\}, [k^2]\cup \{n-2\}$, and $[k^2]\cup\{n-1\}$, form an $\mathcal{N}^+$, as depicted in the diagram below.

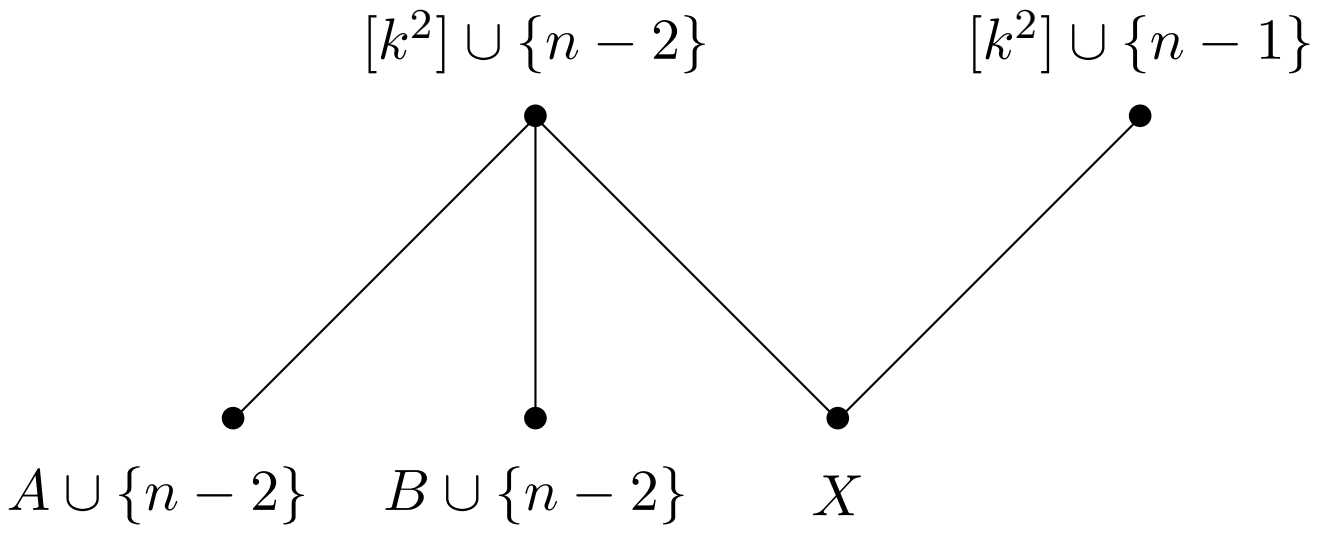
\begin{figure}[h]
    \centering
    \begin{tikzpicture}
        \draw (0,0) -- (0,2) -- (2,0) -- (4,2);
        \draw (-2,0) -- (0,2);
        \node at (0,0) {$\bullet$};
        \node at (-2,0) {$\bullet$};
        \node at (2,0) {$\bullet$};
        \node at (0,2) {$\bullet$};
        \node at (4,2) {$\bullet$};

        \node at (0,2.5) {$[k^2]\cup\{n-2\}$};
        \node at (4,2.5) {$[k^2]\cup\{n-1\}$};
        \node at (2,-0.5) {$X$};
        \node at (0,-0.5) {$B\cup\{n-2\}$};
        \node at (-2.5,-0.5) {$A\cup\{n-2\}$};
    \end{tikzpicture}
    \label{fig:placeholder}
\end{figure}
\FloatBarrier

\noindent\textbf{Case 2.} $X\cap W = \{i\}$ for some $i\in \{n-2,n-1,n\}$.

By relabelling the ground set if necessary, we may assume without loss of generality that $i=n-2$, and so $X = Y \cup \{n-2\}$ for some $Y\subseteq [k^2]$.

If $Y$ is contained in a column, say $Y\subseteq A$ for some $A\in\mathcal{C}$, then $Y$ must be properly contained in it, otherwise $X\in \mathcal{F}$, a contradiction. Hence, $Y\subsetneq A$, and consequently there exists a diagonal $A^\prime\in\mathcal{D}$ such that it intersects the column $A$ in a point outside of $Y$. More formally, there exists $A^\prime\in\mathcal D$ such that $A^\prime\cap A\subseteq A\setminus Y$. We note that this also implies that $Y\subseteq (A^\prime)^c$.

Now let $B,C\in\mathcal{C}$ be two other distinct columns. Clearly $B$ and $C$ are incomparable to $A^\prime$ (both $B\cap A^\prime$ and $C\cap A^\prime$ have size $1$ by construction). Furthermore, $(A^\prime)^c\cup \{n-2,n\}\in\mathcal{F}_n$, and so it is incomparable to $[k^2]\cup \{n-2\}$, $B\cup \{n-2\}$, and $C\cup \{n-2\}$, which are all in $\mathcal{F}_{n-2}$. Moreover, if $Y\neq\emptyset$, $Y$ cannot be a subset of either $B$ or $C$, hence $B\cup\{n-2\}, C\cup\{n-2\}$ and $X$ are pairwise incomparable, yielding the copy of $\mathcal{N}^+$ depicted below.

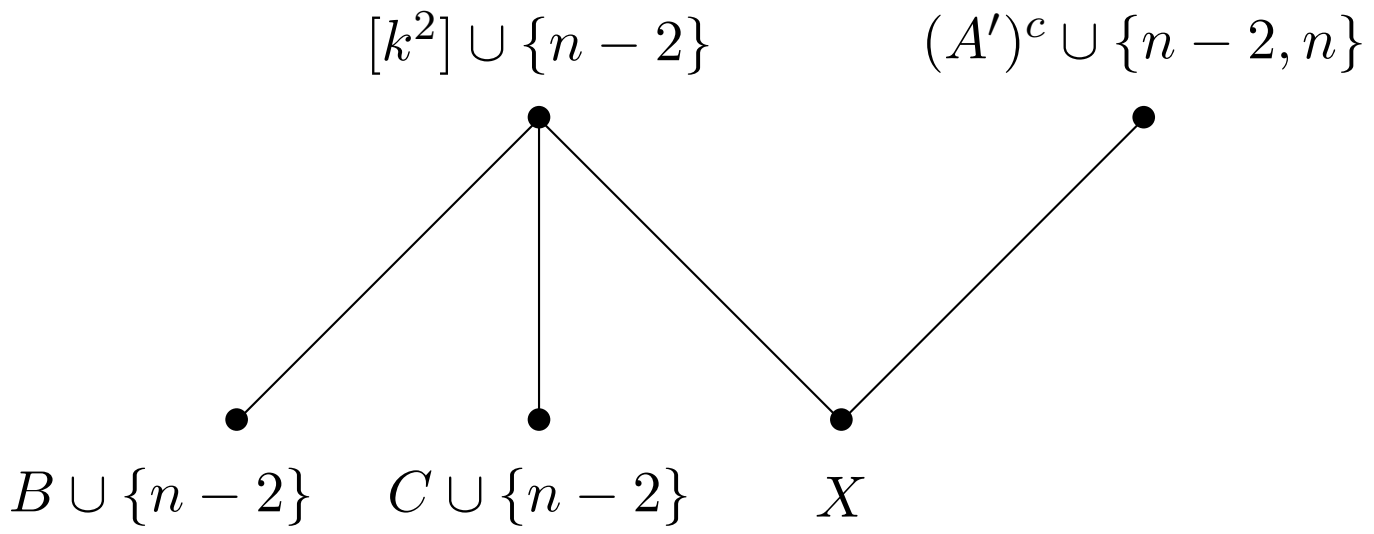
\begin{figure}[h!]
    \centering
    \begin{tikzpicture}
        \draw (0,0) -- (0,2) -- (2,0) -- (4,2);
        \draw (-2,0) -- (0,2);
        \node at (0,0) {$\bullet$};
        \node at (-2,0) {$\bullet$};
        \node at (2,0) {$\bullet$};
        \node at (0,2) {$\bullet$};
        \node at (4,2) {$\bullet$};

        \node at (0,2.5) {$[k^2]\cup\{n-2\}$};
        \node at (4,2.5) {$(A^\prime)^c\cup\{n-2,n\}$};
        \node at (2,-0.5) {$X$};
        \node at (0,-0.5) {$C\cup\{n-2\}$};
        \node at (-2.5,-0.5) {$B\cup\{n-2\}$};
    \end{tikzpicture}
    \label{fig:placeholder}
\end{figure}
\FloatBarrier

Suppose now that $Y = \emptyset$, which in turn implies that $X = \{n-2\}$. Let $D_1,D_2$ and $D_3$ be three distinct diagonals. We then have the following copy of $\mathcal N^+$.
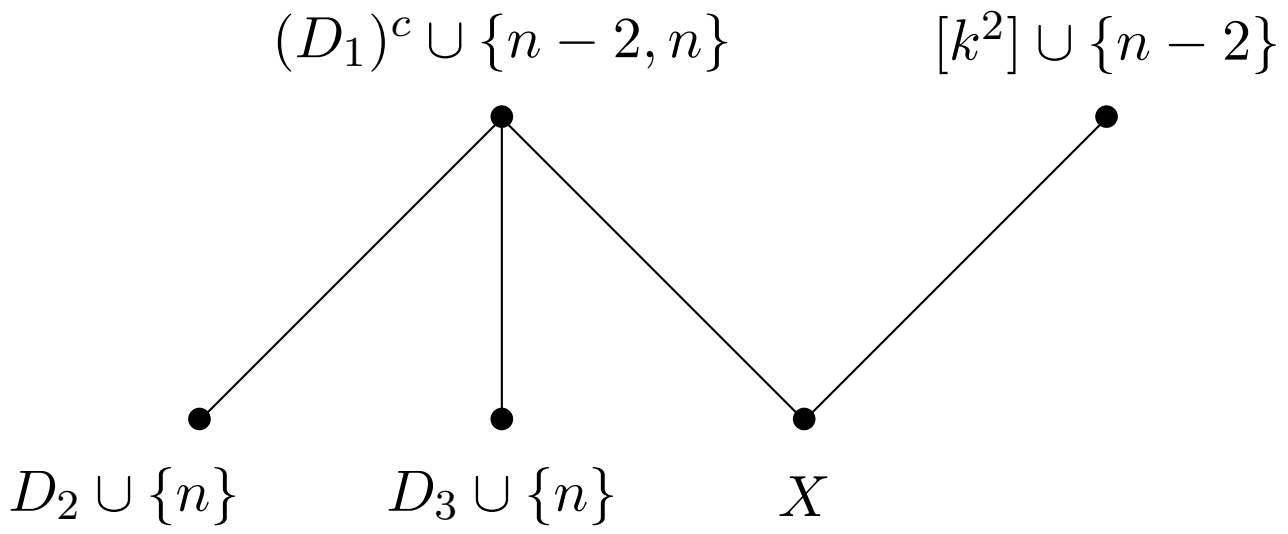
\begin{figure}[h!]
    \centering
    \begin{tikzpicture}
        \draw (0,0) -- (0,2) -- (2,0) -- (4,2);
        \draw (-2,0) -- (0,2);
        \node at (0,0) {$\bullet$};
        \node at (-2,0) {$\bullet$};
        \node at (2,0) {$\bullet$};
        \node at (0,2) {$\bullet$};
        \node at (4,2) {$\bullet$};

        \node at (0,2.5) {$(D_1)^c\cup\{n-2,n\}$};
        \node at (4,2.5) {$[k^2]\cup \{n-2\}$};
        \node at (2,-0.5) {$X$};
        \node at (0,-0.5) {$D_3\cup\{n\}$};
        \node at (-2.5,-0.5) {$D_2\cup\{n\}$};
    \end{tikzpicture}
    \label{fig:placeholder}
\end{figure}

This completes the proof when $Y$ is contained in a column, thus we may now assume that $Y$ is not contained in any column. 

If no column is contained in $Y$, choose $A,B\in\mathcal{C}$ such that $A\neq B$ and $Y$ intersects $A$. This implies that $X=Y\cup\{n-2\}$ and $A^c\cup\{n-2,n-1\}$ are incomparable. Moreover, $X, A\cup\{n-2\}, B\cup\{n-2\}$ are pairwise incomparable. We then have the following copy of $\mathcal{N}^+$.

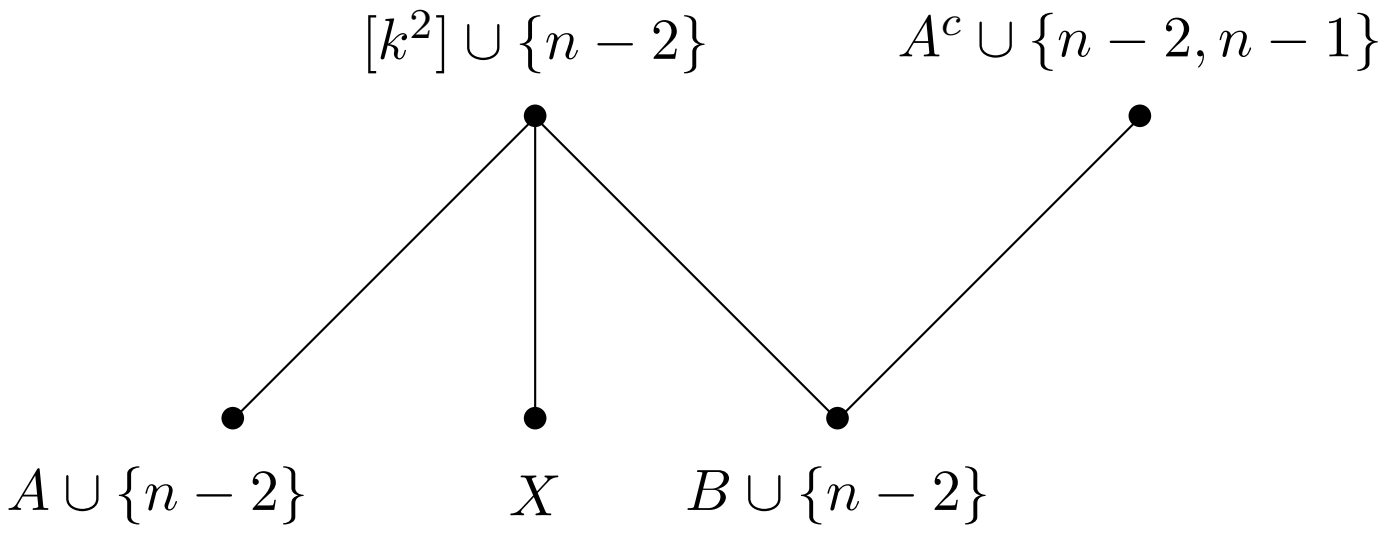
\begin{figure}[h]
    \centering
    \begin{tikzpicture}
        \draw (0,0) -- (0,2) -- (2,0) -- (4,2);
        \draw (-2,0) -- (0,2);
        \node at (0,0) {$\bullet$};
        \node at (-2,0) {$\bullet$};
        \node at (2,0) {$\bullet$};
        \node at (0,2) {$\bullet$};
        \node at (4,2) {$\bullet$};

        \node at (0,2.5) {$[k^2]\cup\{n-2\}$};
        \node at (4,2.5) {$A^c\cup\{n-2,n-1\}$};
        \node at (2,-0.5) {$B\cup \{n-2\}$};
        \node at (0,-0.5) {$X$};
        \node at (-2.5,-0.5) {$A\cup\{n-2\}$};
    \end{tikzpicture}
    \label{fig:placeholder}
\end{figure}
\FloatBarrier

Finally, suppose that there exists a column contained in $Y$, i.e.~$A\subseteq X$ for some $A\in\mathcal{C}$. Since $X\neq [k^2]\cup\{n-2\}\in\mathcal{F}$, we have that there exists $B\in\mathcal{C}$ such that $B\not\subseteq X$. This consequently implies that $B\cup\{n-2\}$ and $X$ are incomparable. 

If there exists a third column $C\in\mathcal{C}\setminus \{A,B\}$ such that $C\cap X\neq\emptyset$, then $X$ and $C^c\cup\{n-2,n-1\}$ are incomparable, which yields the following copy of $\mathcal{N}^+$.

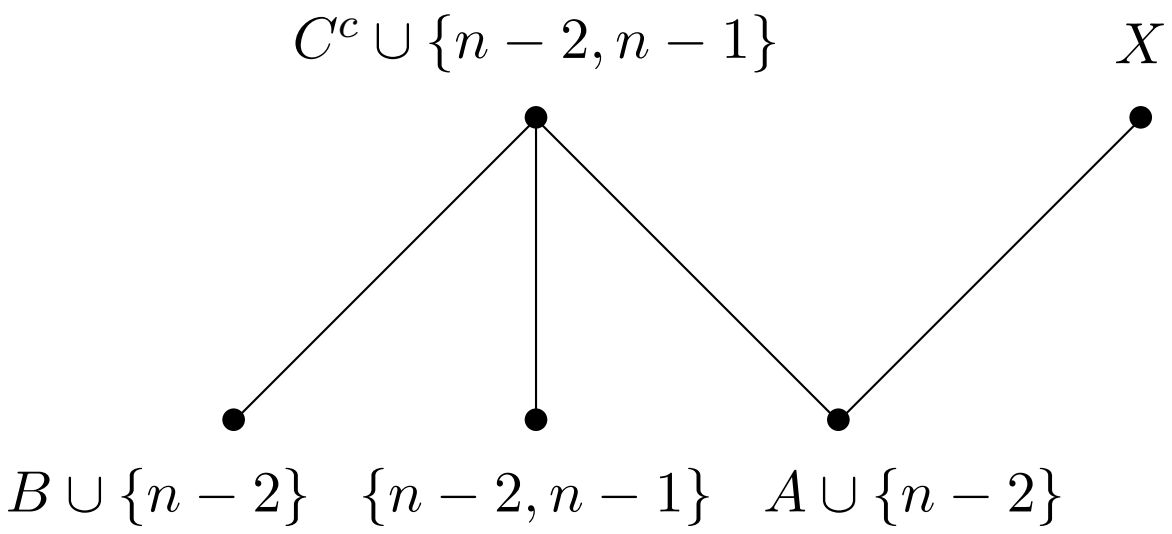
\begin{figure}[h]
    \centering
    \begin{tikzpicture}
        \draw (0,0) -- (0,2) -- (2,0) -- (4,2);
        \draw (-2,0) -- (0,2);
        \node at (0,0) {$\bullet$};
        \node at (-2,0) {$\bullet$};
        \node at (2,0) {$\bullet$};
        \node at (0,2) {$\bullet$};
        \node at (4,2) {$\bullet$};

        \node at (0,2.5) {$C^c\cup\{n-2,n-1\}$};
        \node at (4,2.5) {$X$};
        \node at (2.5,-0.5) {$A\cup\{n-2\}$};
        \node at (0,-0.5) {$\{n-2,n-1\}$};
        \node at (-2.5,-0.5) {$B\cup\{n-2\}$};
    \end{tikzpicture}
    \label{fig:placeholder}
\end{figure}
\FloatBarrier

Finally, suppose that $A$ and $B$ are the only columns that have non-empty intersection with $X$. Therefore we may write $X = A\cup B^\prime\cup \{n-2\}$, where $B^\prime\subsetneq B$. Moreover, $B^\prime\neq \emptyset$, otherwise we have $X\in \mathcal{F}_{n-2}$, a contradiction. This implies that $X$ and $B^c\cup\{n-2,n-1\}$ are incomparable. Let $C$ be any third different column. We then have the following copy of $\mathcal{N}^+$, which completes the proof of the claim when $|X\cap W|=1$.

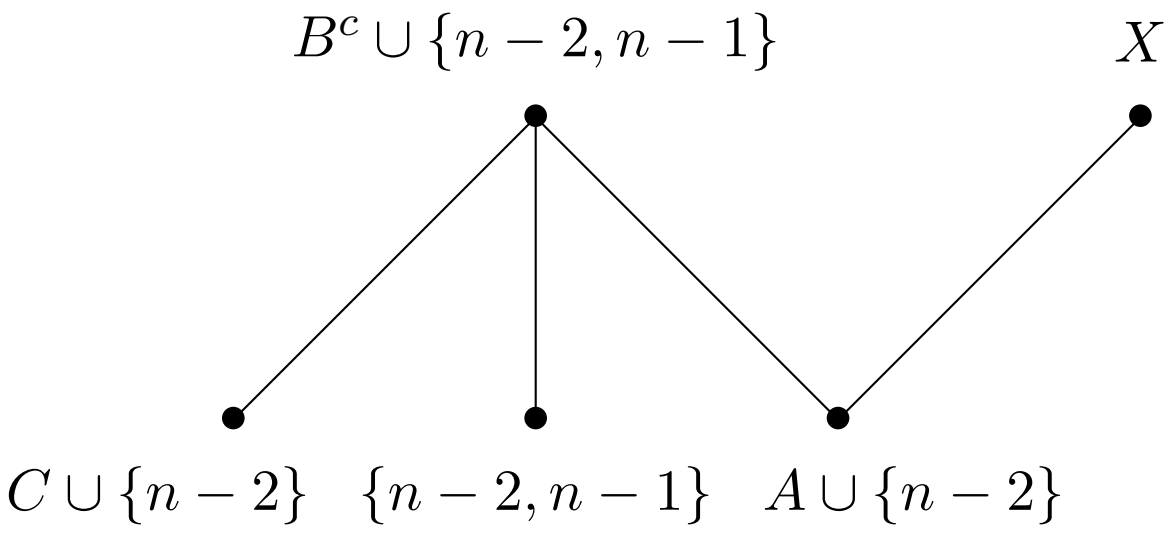
\begin{figure}[h]
    \centering
    \begin{tikzpicture}
        \draw (0,0) -- (0,2) -- (2,0) -- (4,2);
        \draw (-2,0) -- (0,2);
        \node at (0,0) {$\bullet$};
        \node at (-2,0) {$\bullet$};
        \node at (2,0) {$\bullet$};
        \node at (0,2) {$\bullet$};
        \node at (4,2) {$\bullet$};

        \node at (0,2.5) {$B^c\cup \{n-2,n-1\}$};
        \node at (4,2.5) {$X$};
        \node at (2.5,-0.5) {$A\cup \{n-2\}$};
        \node at (0,-0.5) {$\{n-2,n-1\}$};
        \node at (-2.5,-0.5) {$C\cup\{n-2\}$};
    \end{tikzpicture}
    \label{fig:placeholder}
\end{figure}
\FloatBarrier

\noindent\textbf{Case 3.} $X\cap W$ has size at least $2$.

By relabelling, we may assume without loss of generality that $\{n-2,n-1\}\subseteq X$. Let $Y = X\setminus W\subseteq [k^2]$.

First, suppose that there exist two distinct columns $A,B\in\mathcal C$ that are not contained in $Y$. This immediately implies that $A\cup\{n-2\}, B\cup\{n-2\}$ and $X$ are pairwise incomparable. If $X$ has non-empty intersection with a third different column, say $C\in\mathcal C$, then $X$ and $C^c\cup\{n-2,n-1\}$ are incomparable. Indeed, $X\subseteq C^c\cup\{n-2,n-1\}$ is impossible as $X$ contains an element of $C$, whilst $C^c\cup\{n-2,n-1\}\subseteq X$ would imply $A\subseteq Y$, a contradiction. 

We therefore have the following copy of $\mathcal{N}^+$.

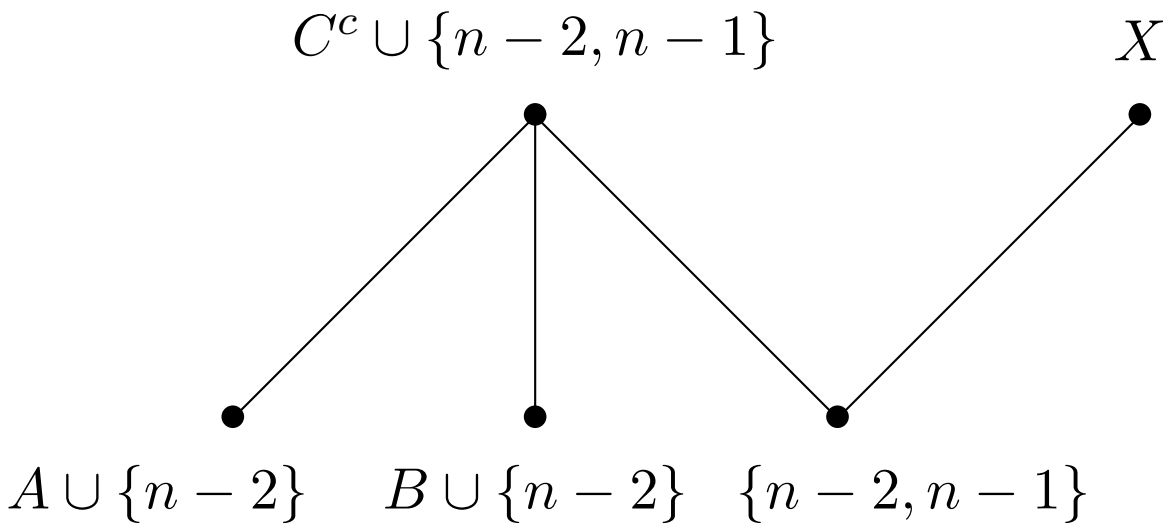
\begin{figure}[h]
    \centering
    \begin{tikzpicture}
        \draw (0,0) -- (0,2) -- (2,0) -- (4,2);
        \draw (-2,0) -- (0,2);
        \node at (0,0) {$\bullet$};
        \node at (-2,0) {$\bullet$};
        \node at (2,0) {$\bullet$};
        \node at (0,2) {$\bullet$};
        \node at (4,2) {$\bullet$};

        \node at (0,2.5) {$C^c\cup\{n-2,n-1\}$};
        \node at (4,2.5) {$X$};
        \node at (2.5,-0.5) {$\{n-2,n-1\}$};
        \node at (0,-0.5) {$B\cup\{n-2\}$};
        \node at (-2.5,-0.5) {$A\cup\{n-2\}$};
    \end{tikzpicture}
    \label{fig:placeholder}
\end{figure}
\FloatBarrier

Suppose now that $A$ and $B$ are the only possible columns that have non-empty intersection with $Y$. We can therefore write $Y = A^\prime\cup B^\prime$ for some $A^\prime\subsetneq A$ and $B^\prime\subsetneq B$.

If both $A^\prime$ and $B^\prime$ are empty, then we must have $X = \{n-2,n-1,n\}$, as otherwise $X\in\mathcal{F}$. In this case, let $A_1,A_2,A_3$ be any 3 distinct columns, and we have the following copy of $\mathcal{N}^+$.

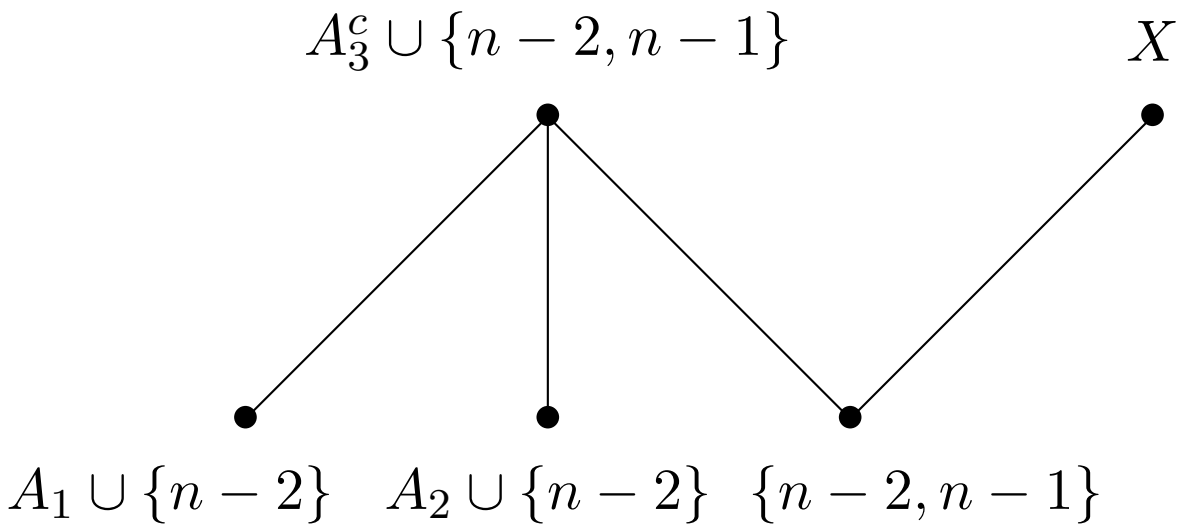
\begin{figure}[h!]
    \centering
    \begin{tikzpicture}
        \draw (0,0) -- (0,2) -- (2,0) -- (4,2);
        \draw (-2,0) -- (0,2);
        \node at (0,0) {$\bullet$};
        \node at (-2,0) {$\bullet$};
        \node at (2,0) {$\bullet$};
        \node at (0,2) {$\bullet$};
        \node at (4,2) {$\bullet$};

        \node at (0,2.5) {$A_3^c\cup\{n-2,n-1\}$};
        \node at (4,2.5) {$X$};
        \node at (2.5,-0.5) {$\{n-2,n-1\}$};
        \node at (0,-0.5) {$A_2\cup\{n-2\}$};
        \node at (-2.5,-0.5) {$A_1\cup\{n-2\}$};
    \end{tikzpicture}
    \label{fig:placeholder}
    \vspace{2em}
\end{figure}
\FloatBarrier

Thus, without loss of generality we may assume that $A^\prime\neq\emptyset$. Let $C\in\mathcal C\setminus\{A,B\}$ be any other column. Clearly $B\cup\{n-2\}, C\cup\{n-2\}$ and $X$ are pairwise incomparable. Furthermore, $X$ cannot be a subset of $A^c\cup\{n-2,n-1\}$ as it contains at least one element of $A$, and $A^c\cup\{n-2,n-1\}$ cannot be a subset of $X$ as this would imply that $B$ is a subset of $Y$, a contradiction. Thus $X$ and $A^c\cup\{n-1,n-2\}$ are incomparable, and we have the following copy of $\mathcal{N}^+$.
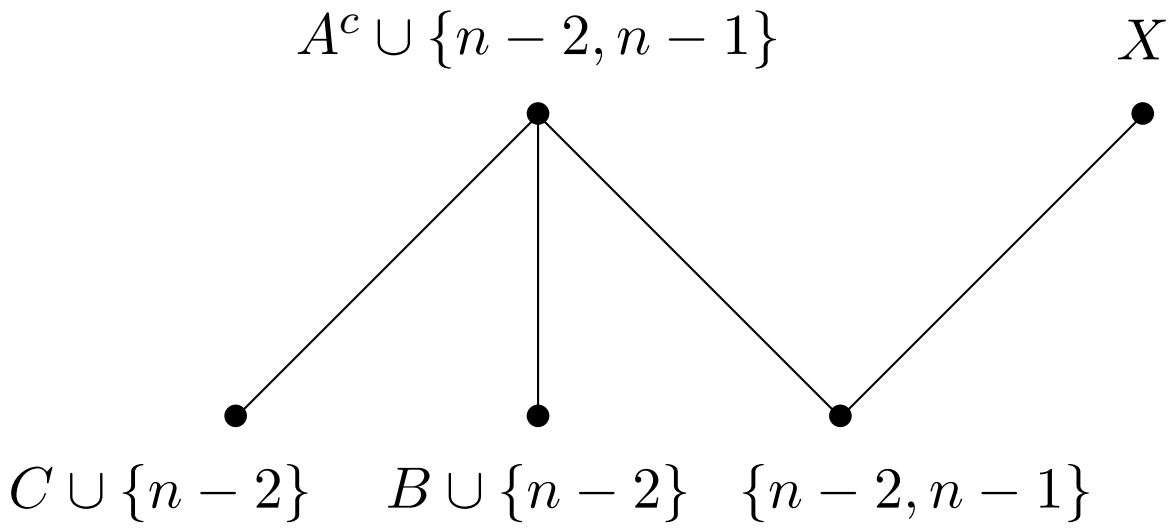
\vspace{1em}
\begin{figure}[h]
    \centering
    \begin{tikzpicture}
        \draw (0,0) -- (0,2) -- (2,0) -- (4,2);
        \draw (-2,0) -- (0,2);
        \node at (0,0) {$\bullet$};
        \node at (-2,0) {$\bullet$};
        \node at (2,0) {$\bullet$};
        \node at (0,2) {$\bullet$};
        \node at (4,2) {$\bullet$};

        \node at (0,2.5) {$A^c\cup\{n-2,n-1\}$};
        \node at (4,2.5) {$X$};
        \node at (2.5,-0.5) {$\{n-2,n-1\}$};
        \node at (0,-0.5) {$B\cup\{n-2\}$};
        \node at (-2.5,-0.5) {$C\cup\{n-2\}$};
    \end{tikzpicture}
    \label{fig:placeholder}
    \vspace{2em}
\end{figure}
\FloatBarrier

Thus, we may assume that at most one column is not contained in $Y$. 

If all columns are contained in $Y$, i.e.~$Y = [k^2]$, then $X = [k^2]\cup\{n-2,n-1\}$, as $X\notin\mathcal F$, and so $X\neq [n]$. Let $A,B\in\mathcal{C}$ be two arbitrary distinct columns and let $C,D\in\mathcal{R}$ be two arbitrary distinct rows. We then have the following copy of $\mathcal{N}^+$.
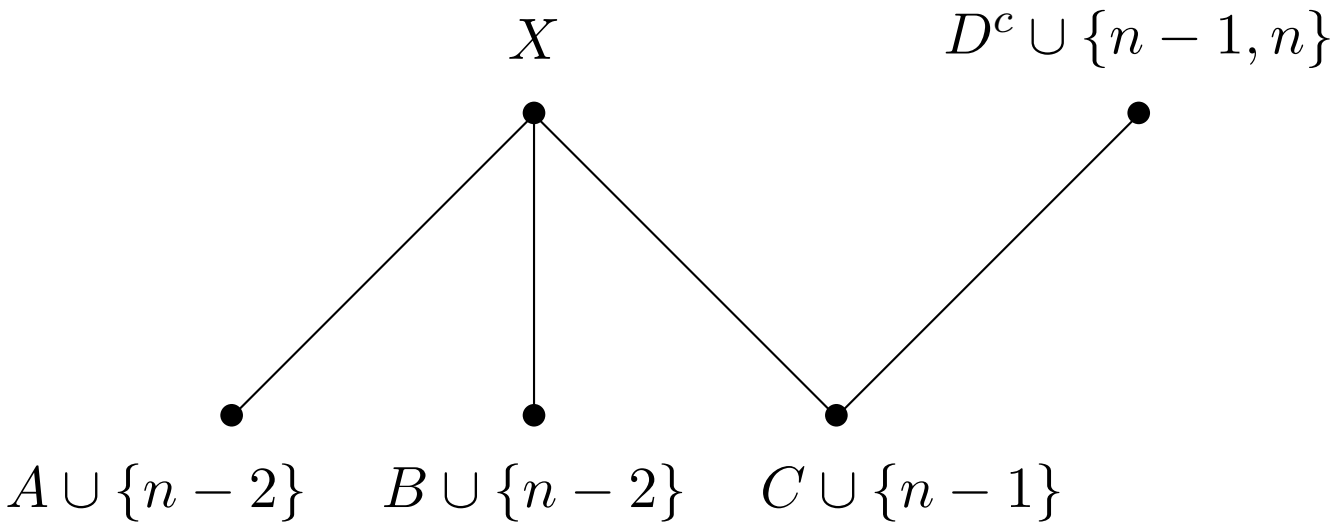
\vspace{1em}
\begin{figure}[h]
    \centering
    \begin{tikzpicture}
        \draw (0,0) -- (0,2) -- (2,0) -- (4,2);
        \draw (-2,0) -- (0,2);
        \node at (0,0) {$\bullet$};
        \node at (-2,0) {$\bullet$};
        \node at (2,0) {$\bullet$};
        \node at (0,2) {$\bullet$};
        \node at (4,2) {$\bullet$};

        \node at (0,2.5) {$X$};
        \node at (4,2.5) {$D^c\cup\{n-1,n\}$};
        \node at (2.5,-0.5) {$C\cup\{n-1\}$};
        \node at (0,-0.5) {$B\cup\{n-2\}$};
        \node at (-2.5,-0.5) {$A\cup\{n-2\}$};
    \end{tikzpicture}
    \label{fig:placeholder}
    \vspace{2em}
\end{figure}
\FloatBarrier

Finally, we may assume that there exists only one column $A\in \mathcal{C}$ which is not a subset of $Y$. Thus, $Y = [k^2]\setminus A^\prime$, for some $A^\prime\subseteq A$ such that $A^\prime\neq\emptyset$. 

If $X\cap W = W$, then let $B\in\mathcal C\setminus\{A\}$. We then have the following copy of $\mathcal{N}^+$.

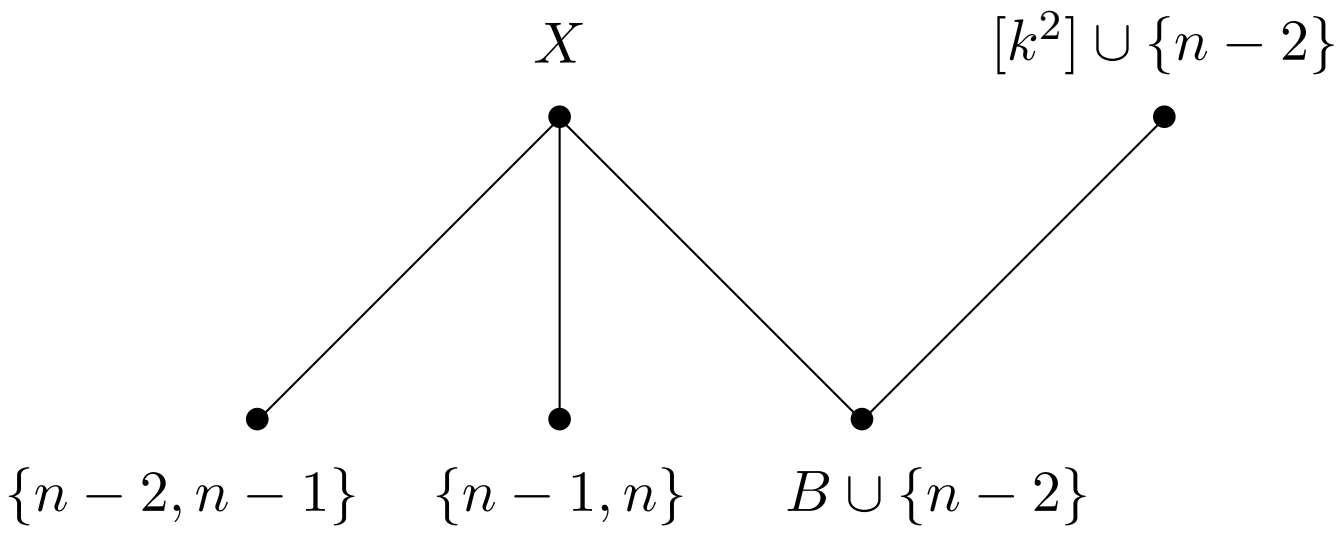
\begin{figure}[h]
    \centering
    \begin{tikzpicture}
        \draw (0,0) -- (0,2) -- (2,0) -- (4,2);
        \draw (-2,0) -- (0,2);
        \node at (0,0) {$\bullet$};
        \node at (-2,0) {$\bullet$};
        \node at (2,0) {$\bullet$};
        \node at (0,2) {$\bullet$};
        \node at (4,2) {$\bullet$};

        \node at (0,2.5) {$X$};
        \node at (4,2.5) {$[k^2]\cup\{n-2\}$};
        \node at (2.5,-0.5) {$B\cup\{n-2\}$};
        \node at (0,-0.5) {$\{n-1,n\}$};
        \node at (-2.5,-0.5) {$\{n-2,n-1\}$};
    \end{tikzpicture}
    \label{fig:placeholder}
\end{figure}
\FloatBarrier

Thus, we may assume that $X\cap W = \{n-2,n-1\}$, and hence $X = ([k^2]\setminus A^\prime)\cup\{n-2,n-1\}$. This immediately implies that $A^\prime\neq A$, as otherwise $X\in\mathcal{F}$, a contradiction. Consequently, there exist distinct rows $R,R^\prime\in \mathcal{R}$ such that $R\cap A^\prime = \emptyset$ and $R^\prime\cap A^\prime\neq\emptyset$. This implies that $R\cup\{n-1\}\subset X$ and that $R^\prime\cup\{n-1\}$ and $X$ are incomparable. Let $R^{\prime\prime}\in\mathcal R$ be any third row. We then have the following copy of $\mathcal{N}^+$, which completes the proof of the claim.

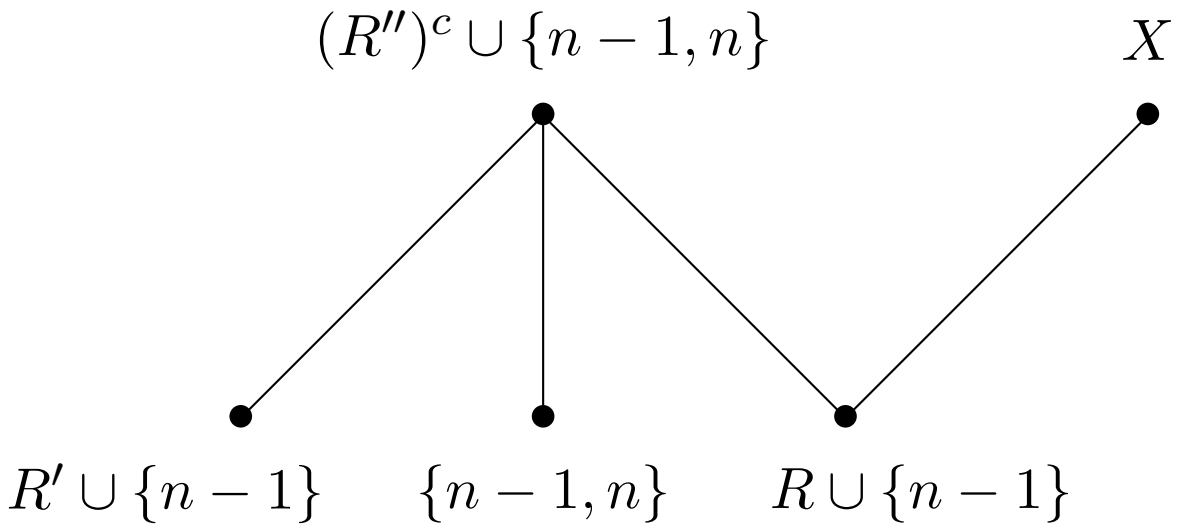
\begin{figure}[h]
    \centering
    \begin{tikzpicture}
        \draw (0,0) -- (0,2) -- (2,0) -- (4,2);
        \draw (-2,0) -- (0,2);
        \node at (0,0) {$\bullet$};
        \node at (-2,0) {$\bullet$};
        \node at (2,0) {$\bullet$};
        \node at (0,2) {$\bullet$};
        \node at (4,2) {$\bullet$};

        \node at (0,2.5) {$(R^{\prime\prime})^c\cup\{n-1,n\}$};
        \node at (4,2.5) {$X$};
        \node at (2.5,-0.5) {$R\cup\{n-1\}$};
        \node at (0,-0.5) {$\{n-1,n\}$};
        \node at (-2.5,-0.5) {$R^\prime\cup\{n-1\}$};
    \end{tikzpicture}
    \label{fig:placeholder}
\end{figure}
\end{proof}
\FloatBarrier

We therefore have that $\mathcal F$ is $\mathcal N^+$-saturated and has size $6k+8$, which implies that $\sat^*(n,\mathcal N^+)\leq6k+8=6\sqrt{n-3}+8$, as claimed.
\end{proof}

We are now ready to show that in fact, for any $n$ large enough we can find an $\mathcal N^+$-saturated family of size roughly $300\sqrt n$ on ground set $[n]$, showing that the order of growth of $\sat^*(n,\mathcal N^+)$ is $\sqrt n$.

\begin{theorem}
    \label{main} Let $n$ be a natural number at least 12. Then $$2\sqrt n\leq\sat^*(n,\mathcal N^+)\leq 300\sqrt{n-3}+8.$$
\end{theorem}
\begin{proof}
Let $k=\lfloor\sqrt{n-3}\rfloor$ and $n'=k^2+3$. Let also $\mathcal F'$ be the $\mathcal N^+$-saturated family of size $6k+8$ (with ground set $[n']$) constructed in Theorem~\ref{special k}. We therefore have an extra $n-n'=(\sqrt{n-3})^2-k^2$ elements to incorporate into our construction -- this is at most $2k$ elements outside of $[n']$.

In the grid used to construct $\mathcal F'$, we place these elements arbitrarily on the main diagonal (the cells with coordinates $(i,i)$) such that each cell has no more than 3 elements. We take the same partitions as before and construct the same type of family based on these partitions. We call this new family $\mathcal F''$. For clarity, $W'=\{n'-2,n'-1,n'\}$.

The same argument as in Theorem~\ref{special k} shows that $\mathcal F''$ is $\mathcal N^+$-free. Furthermore, if $X\notin\mathcal F''$, then the same analysis as above shows that $\mathcal F''\cup\{X\}$ contains an induced copy of $\mathcal N^+$, except in the cases where we use that a proper containment in a column, row or diagonal implies one cell of that column, row or diagonal is empty. This is no longer true in our new family.

Therefore we must consider two cases. First, $X=Y\cup\{i\}$ such that $i\in W'$ and $Y$ is properly contained in a column, row or diagonal, and it meets every single cell of that column, row or diagonal. Since every column, row or diagonal has at most two cells with more than one point, we have at most $3k(2^3-1)^2=3\cdot49k$ such $X$. This is because, having chosen the partition, and having chosen the set of the partition, we must choose two non-empty sets in at most 2 cells of at most 3 points.

The other case is when $X=(([n]\setminus W')\setminus A')\cup\{i,j\}$, $\{i,j\}\subset W'$ and $A\prime$ is a proper subset of a column, row or diagonal that meets all its cells. Similarly, we have at most $3\cdot49k$ such sets. 

Therefore we have at most $6\cdot49k$ sets that might not form an $\mathcal N^+$ when added to $\mathcal F''$. Thus, we add them greedily, one by one, until we saturate $\mathcal F''$. We call this new and final family $\mathcal F$. Clearly $\mathcal F$ is $\mathcal N^+$-saturated with ground set $[n]$, and has size at most $6k+8+6\cdot49k=300k+8$, which finishes the proof, as well as the proof of Theorem~\ref{main2}.
\end{proof}
\section{Remarks and future work}

As far as induced poset saturation is concerned, our result changes the picture considerably, as it was widely believed that the bounded versus linear dichotomy holds, at least in one of the three forms mentioned in the introduction. In particular, we now know, up to a multiplicative constant, how slowly the saturation number of a poset can grow if it is unbounded.

We would like to emphasise that two major questions in the area remain wide open.

Firstly, how fast can the saturation number of a poset grow? More precisely, does there exist a poset $\mathcal P$ with superlinear saturation number? No such poset has been found, and the best general upper bound for $\sat^*(n,\mathcal P)$ is polynomial in $n$, where the degree depends on the size of $\mathcal P$ \cite{polynomial}.

Secondly, as mentioned in the introduction, we are still far from having even a conjectural structural characterisation of the posets with unbounded saturation number. The UCTP is a particularly simple sufficient condition which, unfortunately, is not necessary.

One possible approach towards answering this question is to consider standard operations on posets and study the stability of saturation numbers under them. Indeed, Ivan and Jaffe \cite{gluing} showed that the linear sum of two posets has unbounded saturation number provided that at least one of them has the UCTP and at least two elements. Note that the resulting poset need not have the UCTP. They further conjectured that the linear sum of two posets has unbounded saturation number if and only if at least one of the two posets has unbounded saturation number.

The behaviour of the saturation number under parallel sums appears to be considerably more complicated. For example, the parallel sum of two copies of $C_2$ has linear saturation number, whereas the parallel sum of three copies of $C_2$ has bounded saturation number. Nevertheless, Ivan and Jaffe showed that the parallel sum of a poset with a unique minimal element and a unique maximal element and the one point poset results in a poset with saturation number at most linear \cite{gluing}. 

These results suggest that these operations might lie at the heart of a potential characterisation, but are likely far from being the only ingredients. 

Finally, in light of the result presented in this paper, one can ask whether there is a structural characterisation, or indeed any characterisation analogous to the separability characterisations discussed in the introduction, of the posets with saturation number of order $\sqrt n$, the smallest possible order of growth in the unbounded case.\\

As a side note, the AI claims to have found one poset whose saturation number grows like $n^{\frac{2}{3}}$, and one whose saturation number grows like $n^{\frac{3}{5}}$. These are important claims which we would personally like to understand and absorb well before attempting to incorporate them into the literature.

\bibliographystyle{amsplain}
\bibliography{references}
\textbf{Acknowledgements.} We would like to thank Kada Williams, who independently found with AI a different counterexample to the conjecture. Although we had already obtained our result by the time he contacted us, we are particularly grateful to him for immediately sharing his discovery with us in a spirit of respect and camaraderie.

We would also like to thank Paul Minter for his help with certain figures, particularly the grid image, as well as for his humorous suggestion of calling the poset $\mathcal N^+$ `the camel'.
\Addresses
\end{document}